\documentclass[11pt]{amsart}
\usepackage[utf8]{inputenc}
\usepackage{amssymb}
\usepackage{enumitem}
\usepackage{parskip}
\usepackage[expansion=false]{microtype}
\usepackage[colorlinks=false,pdfborder={0 0 0}]{hyperref}
\usepackage{xurl}

\newtheorem{theorem}{Theorem}[section]
\newtheorem{fact}[theorem]{Fact}
\newtheorem{lemma}[theorem]{Lemma}
\newtheorem{corollary}[theorem]{Corollary}
\numberwithin{equation}{section}

\newcommand{\R}{\mathbb{R}}
\newcommand{\C}{\mathbb{C}}
\newcommand{\Z}{\mathbb{Z}}
\newcommand{\N}{\mathbb{N}}
\renewcommand{\Re}{\operatorname{Re}}
\renewcommand{\Im}{\operatorname{Im}}
\DeclareMathOperator{\vol}{vol}

\title[Every transcendental entire function defines $\Z$]{Every transcendental entire function defines $\Z$ over the real field}
\author{Philipp Hieronymi}
\address{Mathematisches Institut, Universit\"at Bonn, Endenicher Allee 60, 53115 Bonn, Germany}
\email{hieronymi@math.uni-bonn.de}

\begin{document}

\begin{abstract}
Let $f\colon\C^n\to\C$ be an entire function that is not a polynomial. We show that $\Z$ is definable in the expansion $(\R,+,\cdot,f)$ of the real field. Thus in every expansion of the real field that does not define $\Z$, every definable entire function is a polynomial. More generally, $\Z$ is definable in the expansion of the real field by every holomorphic function of one variable with an isolated essential singularity. We also give an example of a closed irreducible analytic curve in $\C^2$ that is not algebraic but is definable in an expansion of the real field that does not define $\Z$. 
\end{abstract}

\maketitle

\section{Introduction}

Chow's theorem states that every closed analytic subset of complex projective space is algebraic. Peterzil and Starchenko \cite[Theorem~5.1]{PS} proved that this holds in much larger generality: every closed analytic subset of $\C^n$ that is definable in an o-minimal expansion of the real field is algebraic. In fact, they prove the analogous statement over an arbitrary real closed field $R$, with $\C$ replaced by $R(\sqrt{-1})$. This definable Chow theorem is one of the cornerstones of the recent phenomenal applications of o-minimality in Diophantine geometry and Hodge theory (see for example \cite{BKT} and \cite{BBT}, and \cite{BT20} for its role in functional transcendence). It is therefore natural to ask how far this theorem can be extended to structures that are not o-minimal.

Let $\mathcal R$ be an expansion of the real field $(\R,+,\cdot)$. When we say a set $X\subseteq\R^n$ is \textbf{definable}, we mean that $X$ is definable in $\mathcal R$, possibly with parameters. If $\mathcal R$ defines $\Z$, then it defines every projective subset of every $\R^m$ (see \cite[(37.6)]{Kechris}), and geometrically wild phenomena, such as space-filling curves, appear among the definable sets. Clearly, an o-minimal expansion cannot define $\Z$. Hence the class of expansions of the real field that do not define $\Z$ is a natural setting to which one might hope to generalize results from o-minimality. This is the setting of Miller's program \cite{Miller}, and we refer the reader to \cite{H25} for a recent survey.

It is easy to see that the definable Chow theorem in the form stated above does not extend to expansions that do not define $\Z$. The structure $(\R,+,\cdot,2^{\Z})$ does not define $\Z$ by van den Dries~\cite[Theorem~III]{vdD}. The set $2^{\N}$ is definable in this structure, and it is infinite, closed and discrete. So it is a definable closed analytic subset of $\C$ of dimension $0$ that is not algebraic. It is also the zero set of the transcendental entire function $\prod_{k\in\N}(1-z/2^k)$. Thus the zero set of a transcendental entire function need not define $\Z$. In Section~\ref{sec:curve}, we give an example of a closed irreducible analytic curve in $\C^2$ that is not algebraic, yet definable in an expansion that does not define $\Z$.

So what does transfer? In the lecture notes of Bakker \cite{Ba19} and of Bakker and Tsimerman \cite{BT20}, the first step of an elementary proof of the definable Chow theorem over $\C$ is the observation that an entire function definable in an o-minimal expansion of the real field is a polynomial (see \cite[Lemma~3.2.4]{BT20}). In this note we show that this function-theoretic version of the definable Chow theorem holds for expansions that do not define $\Z$.

Throughout, an entire function $f\colon\C^n\to\C$, that is, a holomorphic function on all of $\C^n$, is identified with the map
\[
\R^{2n}\to\R^2,\qquad (x_1,y_1,\dots,x_n,y_n)\longmapsto\bigl(\Re f(z),\ \Im f(z)\bigr),
\]
where $z=(z_1,\dots,z_n)$ and $z_j=x_j+iy_j$ for every $j\in\{1,\dots,n\}$. We consider the expansion $(\R,+,\cdot,f)$ of the real field by this map.  We say $f\colon\C^n\to\C$ is \textbf{transcendental} if it is not a polynomial in $z_1,\dots,z_n$. Our main result is the following.

\begin{theorem}\label{thm:main}
Let $f\colon\C^n\to\C$ be a transcendental entire function. Then $\Z$ is definable in $(\R,+,\cdot,f)$.
\end{theorem}

Theorem~\ref{thm:main} reduces to the case $n=1$ by restricting $f$ to a complex line on which it is still transcendental. Such a line exists by a Baire category argument (see Lemma~\ref{lem:line}).

\begin{theorem}\label{thm:one}
Let $f\colon\C\to\C$ be a transcendental entire function. Then $\Z$ is definable in $(\R,+,\cdot,f)$.
\end{theorem}

Theorem~\ref{thm:one} contrasts with the work of Miller and Speissegger \cite{MS20} on expansions of the real field by restrictions of canonical products to $(0,\infty)$, which can be o-minimal or d-minimal.

We prove Theorem~\ref{thm:one} in a more general form. Let $U\subseteq\C$ be open, and let $f\colon U\to\C$ be holomorphic. As for entire functions, we identify $f$ with a map from $U\subseteq\R^2$ to $\R^2$, and we consider the expansion $(\R,+,\cdot,f)$ of the real field by this map. We say that $f$ has an \textbf{isolated essential singularity} at $z_0\in\C\cup\{\infty\}$ if $U$ contains a punctured neighbourhood of $z_0$ and $f$ has an essential singularity at $z_0$. Here a punctured neighbourhood of $\infty$ is a set of the form $\{z\in\C:|z|>\rho\}$ with $\rho>0$.

\begin{theorem}\label{thm:isolated}
Let $U\subseteq\C$ be open, and let $f\colon U\to\C$ be a holomorphic function with an isolated essential singularity. Then $\Z$ is definable in $(\R,+,\cdot,f)$.
\end{theorem}

A transcendental entire function has an essential singularity at $\infty$. So Theorem~\ref{thm:one} is the special case of Theorem~\ref{thm:isolated} with $U=\C$ and $z_0=\infty$.

In Theorem~\ref{thm:isolated}, the structure $(\R,+,\cdot,f)$ can be replaced by $(\R,+,\cdot,\Re f)$. Indeed, $f'=\partial(\Re f)/\partial x-i\,\partial(\Re f)/\partial y$ is definable in $(\R,+,\cdot,\Re f)$, and $f'$ has an isolated essential singularity whenever $f$ has one, because the residue of $f'$ vanishes.

\begin{corollary}\label{cor:rational}
Let $X\subseteq\C$ be finite, and let $f\colon\C\setminus X\to\C$ be holomorphic. If $\Z$ is not definable in $(\R,+,\cdot,f)$, then $f$ is a rational function.
\end{corollary}

Peterzil and Starchenko \cite[Theorem~2.47]{PS01} proved that every holomorphic function on $\C$ minus a finite set that is definable in an o-minimal expansion of the real field is rational. Corollary~\ref{cor:rational} is the analogue of this theorem for expansions that do not define $\Z$. Similarly, Theorem~\ref{thm:isolated} is the analogue of the fact that holomorphic functions definable in an o-minimal expansion of the real field have no isolated essential singularities \cite[Section~2.9]{PS01}.

The analogue of Corollary~\ref{cor:rational} for $n\ge2$ follows from Theorem~\ref{thm:main}. By Hartogs' extension theorem, every holomorphic function $f$ on $\C^n$ minus a finite set extends to an entire function. This extension is definable in $(\R,+,\cdot,f)$, since it differs from $f$ only at finitely many points. So by Theorem~\ref{thm:main}, if $\Z$ is not definable in $(\R,+,\cdot,f)$, then $f$ extends to a polynomial.

We now sketch the proof of Theorem~\ref{thm:isolated}. Using the map $z\mapsto z_0+1/z$, we may assume that $z_0=\infty$. Then near $\infty$, the function $f$ is the sum of a transcendental entire function $F$ and a function that tends to $0$ at $\infty$. The crucial ingredient from complex analysis is the Wiman--Valiron theorem (Fact~\ref{fact:WV}).
%, and Hieronymi's theorem on definable functions on closed discrete sets (Fact~\ref{fact:Hi}). Everything else is proved. 
It states that on most circles $\{|z|=r\}$, near a point of maximal modulus, the function $F$ is well approximated by a monomial of degree $\nu(r)$, where $\nu(r)\to\infty$ as $r\to\infty$. The real part of a monomial vanishes at evenly spaced points of the circle.
So on a short arc of the circle, $\Re f$ has an approximately evenly spaced finite set of zeros whose size tends to infinity with $r$ (see Lemma~\ref{lem:zeros}). In such a situation, $\Z$ becomes definable. There are multiple ways to conclude from here, for example via metric dimensions, using results of Hieronymi and Miller \cite[Theorem~A]{HM20} or of Fornasiero, Hieronymi and Miller \cite{FHM13}.  
%For zeros $z_1,z_2,z_3$ that are $p$ steps and $q$ steps apart, the ratio $\Im(z_2/z_1)/\Im(z_3/z_2)$ is close to $p/q$; this is Lemma~\ref{lem:key}. 
Here we consider the zeros of $\Re f$ on circles whose radii lie in a definable closed discrete set, which Picard's great theorem and a rescaling provide. 
Using Lemma~\ref{lem:key}, we show that the image of the map sending three zeros $z_1,z_2,z_3$ on one of these circles to $\Im(z_2/z_1)/\Im(z_3/z_2)$ is dense in $(0,\infty)$.
Combining this with \cite[Theorem~A]{FH15}, we conclude that $\Z$ is definable. The details are in Section~\ref{sec:main}.

In Section~\ref{sec:complex}, we collect the complex analysis that we need, and we state the Wiman--Valiron theorem. We prove Theorem~\ref{thm:isolated} in Section~\ref{sec:main}, and we deduce Corollary~\ref{cor:rational}, Theorem~\ref{thm:one} and Theorem~\ref{thm:main} there. Section~\ref{sec:curve} contains the example. It does not depend on Sections~\ref{sec:complex} and~\ref{sec:main}.

\medskip\textbf{Notation.} We reserve $j$, $k$, $m$, $n$ for integers. The letter $i$ denotes the imaginary unit. We write $\N$ for the set of natural numbers including $0$.

\subsection*{AI disclosure}
The AI assistant Claude (Anthropic, Claude Opus models, 2026) was used in every aspect of the research for and the preparation of this paper. The author asked the research question and suggested looking at the level sets of $\Re f$. Claude then suggested the Wiman--Valiron theorem and proposed how to use it. All arguments and references have been checked by the author, who takes full responsibility for the content of this paper.

\subsection*{Acknowledgements}
The author was partially supported by the Hausdorff Center for Mathematics, funded by the Deutsche Forschungsgemeinschaft (DFG, German Research Foundation) under Germany's Excellence Strategy -- EXC 2047 -- 390685813.

\section{Complex analysis}\label{sec:complex}

In this section, we recall the Wiman--Valiron theorem, and we use it to prove two lemmas on the distribution of the zeros of $\Re f$ on circles in the complex plane.

Throughout this section, let $\rho_0>0$, and let $f$ be a holomorphic function on $\{z\in\C:|z|>\rho_0\}$ with an essential singularity at $\infty$. By Laurent's theorem, there is a family $(a_n)_{n\in\Z}$ of complex numbers such that for every $z\in\C$ with $|z|>\rho_0$
\[
f(z)=\sum_{n\in\Z}a_nz^n,
\]
and the series $\sum_{n\in\N}a_nz^n$ converges for every $z\in\C$. Set
\[
F(z):=\sum_{n\in\N}a_nz^n\quad\text{and}\quad H(z):=f(z)-F(z).
\]
Then $F$ is entire. If only finitely many $a_n$ with $n\in\N$ were nonzero, then $f$ would have a pole or a removable singularity at $\infty$. So $F$ is transcendental. Moreover, we have $H(z)=\sum_{n\ge1}a_{-n}z^{-n}$. Since this series converges absolutely for $|z|=2\rho_0$, the number $K:=\sum_{n\ge1}|a_{-n}|(2\rho_0)^{1-n}$ is finite, and for every $z\in\C$ with $|z|\ge2\rho_0$
\[
|H(z)|\le\sum_{n\ge1}|a_{-n}||z|^{-n}\le\frac1{|z|}\sum_{n\ge1}|a_{-n}|(2\rho_0)^{1-n}=\frac K{|z|}.
\]
If $f$ is the restriction of an entire function, then $H=0$.

The zeros of a nonconstant holomorphic function are isolated. So for every $c\in\C$, the set $f^{-1}(c)$ has only finitely many points in every compact subset of $\{z\in\C:|z|>\rho_0\}$. The functions $\Re f$ and $\Im f$ are definable in $(\R,+,\cdot,f)$, and so are the sets $f^{-1}(c)$ for $c\in\C$ and $\{z\in\C:\ \Re f(z)=0\}$. By Picard's great theorem, for every $\rho>\rho_0$ the function $f$ takes every value in $\C$, with at most one exception, infinitely often on $\{z\in\C:|z|>\rho\}$.

We recall the following two functions:
\begin{align*}
\mu&\colon(0,\infty)\to(0,\infty),\\
r&\longmapsto\max_{n\in\N}|a_n|r^n, \text{ and }\\
\nu&\colon(0,\infty)\to\N,\\
r&\longmapsto\max\{n\in\N:\ |a_n|r^n=\mu(r)\},
\end{align*}
where $\mu(r)$ is called the \textbf{maximal term} and $\nu(r)$ the \textbf{central index} of $F$ at $r$. Note that 
$\nu$ is nondecreasing and $\nu(r)\to\infty$ as $r\to\infty$. For $r>0$, set 
\[
\mathcal{M}(r):=\{w\in\C:\ |w|=r\text{ and }|F(w)|=\max_{|z|=r}|F(z)|\}.
\]
So $\mathcal{M}(r)$ is the set of points where $F$ attains its maximal modulus on the circle $\{|z|=r\}$. For $\alpha\in(0,1)$, $r>0$ and $w\in \mathcal{M}(r)$, set
\[
D_\alpha(r,w):=\{z\in\C:\ \nu(r)^\alpha|z-w|<r\}.
\]
A set $E\subseteq[1,\infty)$ has \textbf{finite logarithmic measure} if $\int_E dt/t<\infty$. The following is the main tool from complex analysis.

\begin{fact}[Wiman--Valiron theorem]\label{fact:WV}
Let $\alpha\in(\frac12,1)$. Then there is a measurable set $E\subseteq[1,\infty)$ of finite logarithmic measure such that for every $\varepsilon>0$ there is $r_\varepsilon>0$ such that
\[
\bigl|F(z)-(z/w)^{\nu(r)}F(w)\bigr|\le\varepsilon\,\bigl|(z/w)^{\nu(r)}F(w)\bigr|
\]
for every $r\in[r_\varepsilon,\infty)\setminus E$, every $w\in \mathcal{M}(r)$ and every $z\in D_\alpha(r,w)$.
\end{fact}

A proof of Fact~\ref{fact:WV} can be found in Hayman~\cite[Theorems~2, 10 and~11]{Hayman}. For the form in which we state it, see for example Bergweiler and Rempe~\cite[Theorem~4.4]{BR}, whose discs have radius $r/\nu(r)^\gamma$ with $\gamma\in(\frac12,1)$. Fact~\ref{fact:WV} is the case $\gamma=\alpha$. We now use Fact~\ref{fact:WV} to study the distribution of the zeros of $\Re f$ on circles $\{|z|=r\}$ with $r\notin E$.

\begin{lemma}\label{lem:zeros}
Let $\alpha\in(\frac12,1)$, let $\varepsilon\in(0,\frac14]$, let $N\in\N$, and let $E$ be a set as in Fact~\ref{fact:WV} for $F$ and $\alpha$. Then there is $r_*>0$ such that for every $r\in[r_*,\infty)\setminus E$ there is $x\in\R$ such that for every $s\in\{0,\dots,N\}$ there is $y\in \R$ with 
\[
\Re f(re^{iy})=0,\text{ and } |y-x-s\pi/\nu(r)|\le2\varepsilon/\nu(r).
\]
\end{lemma}

\begin{proof}
By Fact~\ref{fact:WV} for $\varepsilon/2$, there is $r_\varepsilon>0$ such that 
\[
|F(z)-(z/w)^{\nu(r)}F(w)|\le\tfrac\varepsilon2|(z/w)^{\nu(r)}F(w)|
\]
for every $r\in[r_\varepsilon,\infty)\setminus E$, every $w\in \mathcal{M}(r)$ and every $z\in D_\alpha(r,w)$. The function $r\mapsto\max_{|z|=r}|F(z)|$ is nondecreasing by the maximum principle, and it tends to $\infty$ as $r\to\infty$ by Liouville's theorem. Since moreover $\nu$ is nondecreasing and $\nu(r)\to\infty$ as $r\to\infty$, there is $r_*\ge\max\{r_\varepsilon,2\rho_0\}$ such that for every $r\ge r_*$
\[
 \nu(r)^{1-\alpha}\ge(N+1)\pi+1\quad\text{and}\quad K/r\le\tfrac\varepsilon2\max_{|z|=r}|F(z)|.
\]
Let $r\in[r_*,\infty)\setminus E$ and $w\in \mathcal{M}(r)$. For ease of notation, set $n:=\nu(r)$. Since the zeros of $F$ are isolated, $F$ does not vanish identically on the circle $\{|z|=r\}$. So $F(w)\ne0$, because $|F(w)|$ is the maximum of $|F|$ on this circle. Let $\xi,\varphi\in\R$ be such that 
\[
w=re^{i\xi} \text{ and } F(w)=|F(w)|e^{i\varphi}.
\]
Set $I:=(\xi-n^{-\alpha},\xi+n^{-\alpha})$. For every $\theta\in I$, 
\[
|re^{i\theta}-w|=r|e^{i(\theta-\xi)}-1|\le r|\theta-\xi|<rn^{-\alpha},
\]
because $|e^{iu}-1|=\bigl|\int_0^uie^{iv}\,dv\bigr|\le|u|$ for every $u\in\R$. Hence $re^{i\theta}\in D_\alpha(r,w)$. For $\theta\in\R$, set 
\[
\psi(\theta):=\varphi+n(\theta-\xi).
\]
Then for every $\theta\in I$ 
\[
(re^{i\theta}/w)^nF(w)=|F(w)|e^{i\psi(\theta)},
\]
and hence by the choice of $r_\varepsilon$ and $r_*$, 
\[
 \bigl|F(re^{i\theta})-|F(w)|e^{i\psi(\theta)}\bigr|\le\tfrac\varepsilon2|F(w)|\quad\text{and}\quad|H(re^{i\theta})|\le\tfrac\varepsilon2|F(w)|.
\]
Since $f=F+H$, taking real parts, we get for every $\theta\in I$
\begin{equation}\label{eq:real}
\bigl|\Re f(re^{i\theta})-|F(w)|\cos\psi(\theta)\bigr|\le\varepsilon|F(w)|.
\end{equation}

Let $x \in \R$ be the least real number with $x\ge\xi$ and $\psi(x)\in\frac\pi2+\pi\Z$. Then
\[0\le n(x-\xi)<\pi.\]
Let $s \in\{0,\dots,N\}$. Set 
\[
 t:=x+s\pi/n \text{ and } t^\pm:=t\pm2\varepsilon/n.
\]
 Then $\psi(t)\in\frac\pi2+\pi\Z$ and $0\le n(t-\xi)<(N+1)\pi$. Hence 
 \[
 |t^\pm-\xi|<((N+1)\pi+\frac12)/n\le n^{-\alpha},
 \]because $2\varepsilon\le\frac12$ and $n^{1-\alpha}\ge(N+1)\pi+1$. Thus $t^-,t^+\in I$.

Since $\cos\psi(t)=0$, we have $|\sin\psi(t)|=1$ and
\[
\cos\psi(t^\pm)=\cos(\psi(t)\pm2\varepsilon)=\mp\sin\psi(t)\sin2\varepsilon.
\]
Moreover, we have $\sin2\varepsilon\ge4\varepsilon/\pi>\varepsilon$, because $\sin$ is concave on $[0,\frac\pi2]$. So by \eqref{eq:real}, the numbers $\Re f(re^{it^-})$ and $\Re f(re^{it^+})$ are nonzero and have opposite signs. By the intermediate value theorem, there is $y\in[t^-,t^+]$ with $\Re f(re^{iy})=0$. Since $y\in[t^-,t^+]$, we have
\[
|y-x-s\pi/n|=|y-t|\le2\varepsilon/n.
\]
Thus the statement of the lemma holds.
\end{proof}

\begin{lemma}[Key lemma]\label{lem:key}
Let $\alpha\in(\frac12,1)$, and let $E$ be a set as in Fact~\ref{fact:WV} for $F$ and $\alpha$. Let $p,q\in\N$ with $p,q\ge1$, and let $\delta\in(0,1)$. Then there is $r_*>0$ such that for every $r\in[r_*,\infty)\setminus E$ there are $z_1,z_2,z_3 \in \C$ such that 
\begin{enumerate}
    \item $|z_j| =r$ and $\Re f(z_j) = 0$ for $j=1,2,3$, and 
    \item $\Im(\frac{z_3}{z_2})\ne0$ and 
    \[
(1-\delta)\frac pq\ <\ \frac{\Im(\frac{z_2}{z_1})}{\Im(\frac{z_3}{z_2})}\ <\ (1+\delta)\frac pq .
\]
\end{enumerate}
\end{lemma}

\begin{proof}
Let $\eta>1$ be such that $\eta^2<1+\delta$ and $\eta^{-2}>1-\delta$. Let $\varepsilon\in(0,\frac14]$ be such that $\frac{1+2\varepsilon}{1-2\varepsilon}\le\eta$.
By Lemma~\ref{lem:zeros} for $\varepsilon$ and $N:=p+q$, and since $\nu(r)\to\infty$ as $r\to\infty$ and $\sin t/t\to1$ as $t\to0$, there is $r_*>0$ such that for every $r\in[r_*,\infty)\setminus E$ 
\begin{enumerate}
    \item[(i)] $\sin t\ge\eta^{-1}t$ for every $t\in(0,2(p+q)\pi/\nu(r)]$,
    \item[(ii)] there are $x\in\R$ and $y_0,\dots,y_{p+q}\in\R$ such that for every $s\in\{0,\dots,p+q\}$
    \[ \Re f(re^{iy_s})=0 \text{  and } |y_s-x-s\pi/\nu(r)|\le2\varepsilon/\nu(r).
    \]
\end{enumerate}
Let $r\in[r_*,\infty)\setminus E$, set $n:=\nu(r)$, and let $x\in\R$ and $y_0,\dots,y_{p+q}\in\R$ satisfy (ii).

Set $\Delta_1:=y_p-y_0$ and $\Delta_2:=y_{p+q}-y_p$. By (ii),
\[
\Bigl|\Delta_1-\frac{p\pi}n\Bigr|\le\Bigl|y_p-x-\frac{p\pi}n\Bigr|+|y_0-x|\le\frac{4\varepsilon}n\le2\varepsilon\,\frac{p\pi}n,
\]
and
\[
\Bigl|\Delta_2-\frac{q\pi}n\Bigr|\le\Bigl|y_{p+q}-x-\frac{(p+q)\pi}n\Bigr|+\Bigl|y_p-x-\frac{p\pi}n\Bigr|\le\frac{4\varepsilon}n\le2\varepsilon\,\frac{q\pi}n.
\]
Thus 
\[
\Delta_1\in[(1-2\varepsilon)p\pi/n,(1+2\varepsilon)p\pi/n] \text{ and  } \Delta_2\in[(1-2\varepsilon)q\pi/n,(1+2\varepsilon)q\pi/n].
\]
By the choice of $\varepsilon$, we get that
\[
\eta^{-1}\frac pq\le \frac{\Delta_1}{\Delta_2}\le\eta\frac pq \text{ and } 0<\Delta_1,\Delta_2\le2(p+q)\pi/n.
\]

Set $z_1:=re^{iy_0}$ and $z_2:=re^{iy_p}$ and $z_3:=re^{iy_{p+q}}$. By (ii) this choice of $z_1,z_2,z_3$ satisfies (1). It is left to show that (2) holds. We have 
\[
\frac{z_2}{z_1}=e^{i\Delta_1}, \quad \frac{z_3}{z_2}=e^{i\Delta_2}, \quad \Im(\frac{z_2}{z_1})=\sin\Delta_1 \text{ and }\Im(\frac{z_3}{z_2})=\sin\Delta_2.
\]
 By (i), we have for $j\in\{1,2\}$
 \[\eta^{-1}\Delta_j\le\sin\Delta_j\le\Delta_j.\]
  In particular, we have $\Im(z_3/z_2)>0$. Thus 
  \[
  (1-\delta)\frac pq<\eta^{-2}\frac pq\le\eta^{-1}\frac{\Delta_1}{\Delta_2}\le\frac{\Im(z_2/z_1)}{\Im(z_3/z_2)}\le\eta\frac{\Delta_1}{\Delta_2}\le\eta^2\frac pq<(1+\delta)\frac pq.
  \]
\end{proof}

\section{Proofs of the theorems}\label{sec:main}

In this section, we prove Theorem~\ref{thm:isolated}, and we deduce Corollary~\ref{cor:rational}, Theorem~\ref{thm:one} and Theorem~\ref{thm:main}. The following is the main tool from definability theory in this paper. Here a subset of $\R$ is \textbf{somewhere dense} if its closure has nonempty interior.

\begin{fact}[{\cite[Theorem~A]{FH15}}]\label{fact:Hi}
Let $\mathcal R$ be an expansion of $(\R,+,\cdot)$, let $m\ge1$, let $D\subseteq\R^m$ be discrete and definable in $\mathcal R$, and let $g\colon\R^m\to\R$ be definable in $\mathcal R$ such that $g(D)$ is somewhere dense. Then $\mathcal R$ defines $\Z$.
\end{fact}

Since every expansion of the real field is definably complete, \cite[Theorem~A]{FH15} shows that $\mathcal R$ defines a discrete subring of $\R$. The only such subring is $\Z$. For $D\subseteq\R$, Fact~\ref{fact:Hi} also follows from \cite[Theorem~A]{Hi11}, and the proof given there is easily adjusted to give Fact~\ref{fact:Hi} in general.

\begin{proof}[Proof of Theorem~\ref{thm:isolated}]
Let $z_0\in\C\cup\{\infty\}$ be such that $f$ has an isolated essential singularity at $z_0$. Suppose first that $z_0\in\C$, and let $\rho_0>0$ be such that $\{z\in\C:0<|z-z_0|<1/\rho_0\}\subseteq U$. Then $z\mapsto f(z_0+1/z)$ is a holomorphic function on $\{z\in\C:|z|>\rho_0\}$ with an essential singularity at $\infty$, and it is definable in $(\R,+,\cdot,f)$ with the parameter $z_0$. So we may assume that $z_0=\infty$. After restricting $f$, we may also assume that $U=\{z\in\C:|z|>\rho_0\}$ for some $\rho_0>0$. So $f$ satisfies the assumptions of Section~\ref{sec:complex}. Let $F$ be the entire function defined there.

Let $\alpha\in(\frac12,1)$, and let $E$ be a set as in Fact~\ref{fact:WV} for $F$ and $\alpha$. For $\rho>\rho_0$, set
\[
Z_\rho:=\{z\in\C:\ |z|=\rho\ \wedge\ \Re f(z)=0\}.
\]
There are no $\rho,\rho'$ with $\rho_0<\rho<\rho'$ such that $\Re f$ vanishes identically on both circles $\{|z|=\rho\}$ and $\{|z|=\rho'\}$. Otherwise $\Re f$ would vanish on the annulus $\{\rho\le|z|\le\rho'\}$ by the maximum principle for the harmonic functions $\Re f$ and $-{\Re f}$, and so $f$ would be constant by the open mapping theorem and the identity theorem. So there is $\rho_1\ge2\rho_0$ such that for every $\rho\ge\rho_1$, the function $\Re f$ does not vanish identically on the circle $\{|z|=\rho\}$. Hence $Z_\rho$ is finite for every $\rho\ge\rho_1$, because $\theta\mapsto\Re f(\rho e^{i\theta})$ is real-analytic.

By Picard's great theorem, the function $f$ takes one of the values $0$ and $1$ infinitely often on $\{z\in\C:|z|>\rho_1\}$. Let $c\in\{0,1\}$ be such that the set $A:=f^{-1}(c)\cap\{z\in\C:|z|\ge \rho_1\}$ is infinite. Since $\{z\in\C:\rho_1\le|z|\le\rho\}$ is a compact subset of $\{z\in\C:|z|>\rho_0\}$ for every $\rho\ge\rho_1$, the set $A$ has only finitely many points in every bounded set.

For $u\in A$, set $B_u:=\{\lambda\in[1,2]:\lambda|u|\in E\}$. Then $B_u=\frac1{|u|}\bigl(E\cap[|u|,2|u|]\bigr)$, and hence
\[
\vol(B_u)=\frac{\vol(E\cap[|u|,2|u|])}{|u|}\le2\int_{E\cap[|u|,2|u|]}\frac{dt}{t}\le2\int_{E\cap[|u|,\infty)}\frac{dt}{t}.
\]
Since $E$ has finite logarithmic measure, there is a sequence $(u_k)_{k\in\N}$ in $A$ with $|u_k|\to\infty$ as $k\to\infty$ and $\vol(B_{u_k})\le2^{-k-2}$ for every $k\in\N$. Then 
\[
\vol\bigl(\bigcup_{k\in\N}B_{u_k}\bigr)\le\frac12<1.
\]
Hence there is $\lambda\in[1,2]$ with $\lambda|u_k|\notin E$ for every $k\in\N$. Fix such a $\lambda$ and set $\Lambda:=\{\lambda|u|:u\in A\}$ and $r_k:=\lambda|u_k|$ for $k\in\N$. Then $\Lambda\subseteq[\rho_1,\infty)$, because $\lambda\ge1$. Moreover, the set $\Lambda$ is definable with the parameters $\lambda$ and $\rho_1$, it has only finitely many points in every bounded set, and $r_k\in\Lambda\setminus E$ with $r_k\to\infty$ as $k\to\infty$.

Set \[Y:=\{z\in\C:\ |z|\in\Lambda\ \wedge\ \Re f(z)=0\}.\] Since $\Lambda\subseteq[\rho_1,\infty)$ has only finitely many points in every bounded set and $Z_\rho$ is finite for every $\rho\ge\rho_1$, the set $Y$ has only finitely many points in every bounded set. In particular, the set $Y$ is discrete, and hence so is $Y^3\subseteq\C^3=\R^6$. The set $Y$ is definable, because $\Lambda$ is. Define $g\colon\C^3\to\R$ by
\[
g(z_1,z_2,z_3):=\begin{cases}\dfrac{\Im(\frac{z_2}{z_1})}{\Im(\frac{z_3}{z_2})}&\text{if }|z_1|=|z_2|=|z_3|>0\text{ and }\Im(\frac{z_3}{z_2})\ne0,\\[3mm] 0&\text{otherwise.}\end{cases}
\]
This map is semialgebraic. By Fact~\ref{fact:Hi}, it is enough to show that $g(Y^3)$ is dense in $(0,\infty)$. 
 
Let $p,q\in\N$ with $p,q\ge1$, and let $\delta\in(0,1)$. Let $r_*$ be as in Lemma~\ref{lem:key} for $p$, $q$ and $\delta$, and let $k\in\N$ be such that $r_k\ge r_*$. Since $r_k\notin E$, Lemma~\ref{lem:key} gives zeros $z_1,z_2,z_3$ of $\Re f$ on the circle $\{|z|=r_k\}$ such that $\Im(z_3/z_2)\ne0$ and
\[
(1-\delta)\frac pq<\frac{\Im(z_2/z_1)}{\Im(z_3/z_2)}<(1+\delta)\frac pq.
\]
Since $r_k\in\Lambda$, we have that $z_1,z_2,z_3\in Y$ and
\[
g(z_1,z_2,z_3)\in\bigl((1-\delta)\frac pq,(1+\delta)\frac pq\bigr).
\]
Hence $g(Y^3)$ is dense in $(0,\infty)$.
\end{proof}

\begin{proof}[Proof of Corollary~\ref{cor:rational}]
By Theorem~\ref{thm:isolated}, the function $f$ has no essential singularity at a point of $X\cup\{\infty\}$. So every point of $X\cup\{\infty\}$ is a removable singularity or a pole of $f$. Hence $f$ extends to a meromorphic function on the Riemann sphere, and so $f$ is a rational function.
\end{proof}

\begin{proof}[Proof of Theorem~\ref{thm:one}]
A transcendental entire function has an essential singularity at $\infty$, since otherwise it would be a polynomial. So Theorem~\ref{thm:one} is the case $U=\C$ and $z_0=\infty$ of Theorem~\ref{thm:isolated}.
\end{proof}

We now deduce Theorem~\ref{thm:main} from Theorem~\ref{thm:one}. We restrict $f$ to a complex line through the origin on which it is still transcendental.

Let $f\colon\C^n\to\C$ be entire. Its power series converges on all of $\C^n$. Grouping terms by total degree, we write $f=\sum_{k\in\N}P_k$, where $P_k$ is a homogeneous polynomial of degree $k$. Then $f$ is a polynomial if and only if $P_k=0$ for all large $k$. For $b\in\C^n$, the restriction of $f$ to the line $\C b$ is the entire function
\begin{equation}\label{eq:line}
g_b(t):=f(tb)=\sum_{k\in\N}P_k(b)\,t^k .
\end{equation}
So $g_b$ is a polynomial if and only if $P_k(b)=0$ for all but finitely many $k$.

\begin{lemma}\label{lem:line}
Let $f\colon\C^n\to\C$ be a transcendental entire function. Then the set of $b\in\C^n$ such that $g_b$ is transcendental is dense in $\C^n$.
\end{lemma}

\begin{proof}
For $d\in\N$, set 
\[
V_d:=\bigcap_{k>d}\{b\in\C^n:P_k(b)=0\}.
\]
Each $V_d$ is closed. By \eqref{eq:line}, the function $g_b$ is a polynomial if and only if $b\in\bigcup_{d\in\N}V_d$. Let $d\in\N$. Since $f$ is transcendental, there is $k>d$ with $P_k\ne0$. A polynomial that vanishes on a nonempty open subset of $\C^n$ is zero. So $\{P_k=0\}$ has empty interior, and hence so has $V_d\subseteq\{P_k=0\}$. By the Baire category theorem, the complement of $\bigcup_{d\in\N}V_d$ is dense.
\end{proof}

\begin{proof}[Proof of Theorem~\ref{thm:main}]
By Lemma~\ref{lem:line}, there is $b=(b_1,\dots,b_n)\in\C^n$ such that $g_b(t)=f(tb_1,\dots,tb_n)$ is a transcendental entire function of one variable. The map $t\mapsto(tb_1,\dots,tb_n)$ is given by complex multiplication with the parameters $b_1,\dots,b_n$. So $g_b$, regarded as a map $\R^2\to\R^2$, is definable in $(\R,+,\cdot,f)$. By Theorem~\ref{thm:one}, the set $\Z$ is definable in $(\R,+,\cdot,g_b)$, and hence in $(\R,+,\cdot,f)$.
\end{proof}

\section{An example}\label{sec:curve}
In this section, we give a closed irreducible analytic curve in $\C^2$ that is not algebraic, but definable in an expansion of the real field that does not define $\Z$. Let 
\[
S:=\{e^{(1+i)t}:t\in\R\}\subseteq\C=\R^2
\]
be the logarithmic spiral. By an observation of Miller and Speissegger (see the corollary after \cite[Theorem~3.4.2]{Miller}), the structure $\mathcal S:=(\R,+,\cdot,S)$ is d-minimal and hence does not define $\Z$.

Let $\phi\colon\C\to\C^2$ be given by 
\[
\phi(s):=(2\cosh s,\,2\cos s) = (e^s+e^{-s},e^{is}+e^{-is}), 
\]
and set $A:=\phi(\C)$. We will now verify the following observations:
\begin{enumerate}[label=(\arabic*)]
\item $A$ is a closed irreducible analytic subset of $\C^2$ of dimension $1$,
\item $A$ is not algebraic, and
\item $A$ is definable in $\mathcal S$.
\end{enumerate}

 For (1), let $s=\sigma+i\tau$ with $\sigma,\tau\in\R$. Then 
 \[ |2\cosh s|\ge e^{|\sigma|}-1 \text{ and } |2\cos s|\ge e^{|\tau|}-1.\]
 So the preimage of a bounded set under $\phi$ is bounded, and hence $\phi$ is proper. 
Now (1) follows from Remmert's proper mapping theorem, because $\phi$ is not constant. The set $A$ is irreducible, because it is the image of the irreducible space $\C$ under $\phi$.
 
(2) Let $x\in\C$ and let $s\in\C$ with $2\cosh s=x$. For $k\in\Z$, 
\[
\phi(s+2\pi ik)=(x,y_k), \text{ where } y_k=e^{is}e^{-2\pi k}+e^{-is}e^{2\pi k}.
\]
Thus $A\cap(\{x\}\times\C)$ is infinite for every $x\in\C$. Since $A\ne\C^2$ by (1), the set $A$ is not algebraic.
 
We now prove statement (3). Since $re^{i\log r}$ is the unique point of $S$ of modulus $r$ for $r \in \R_{>0}$, the map 
\begin{align*}
(-)^i & : \R_{>0} \to \C\\
r&\mapsto e^{i\log r}
\end{align*}
 is definable in $\mathcal S$. Let $s=\sigma+i\tau$ with $\sigma,\tau\in\R$, and set $a:=e^\sigma$ and $b:=e^{-\tau}$. Then $a^i=e^{i\sigma}$ and $b^{-i}=e^{i\tau}$, and hence
\[
e^s=e^\sigma e^{i\tau}=a\,b^{-i}\qquad\text{and}\qquad e^{is}=e^{-\tau}e^{i\sigma}=b\,a^{i}.
\]
Since the map $\sigma+i\tau\mapsto(e^\sigma,e^{-\tau})$ is a bijection from $\C$ onto $(0,\infty)^2$, we have that
\[
A=\bigl\{\bigl(a\,b^{-i}+a^{-1}b^{i},\ b\,a^{i}+b^{-1}a^{-i}\bigr):\ a,b>0\bigr\}.
\]
Thus $A$ is definable in $\mathcal S$.

\bibliographystyle{amsplain}
\bibliography{transcendental_defines_Z}
\end{document}